\documentclass{amsart}
\usepackage{amssymb}
\usepackage{amsmath}
\usepackage{amsfonts, latexsym}
\usepackage{color,graphics}
\usepackage{graphicx}
\usepackage{cite}
\usepackage{hyperref}
\usepackage{nicefrac}

\newcommand{\cpv}{-\!\!\!\!\!\!\!\!\;\int}

\newtheorem{theorem}{Theorem}[section]

\newtheorem{lemma}[theorem]{Lemma}

\newtheorem{definition}[theorem]{Definition}
\newtheorem{example}[theorem]{Example}
\newtheorem{remark}[theorem]{Remark}

\begin{document}

\author{Steven B. Damelin}
\address{zbMATH Open, Department of Mathematics, FIZ Karlsruhe---Leibniz Institute for Information Infrastructure, Hermann-von-Helmholtz-Platz 1, 76344 Eggenstein-Leo\-poldshafen, Germany\newline
European Mathematical Society and\newline
Fakultät Angewandte Natur- und Geisteswissenschaften, Technische Hochschule Würz\-burg-Schweinfurt, Ignaz-Schön-Str.\ 11,
97421 Schweinfurt, Germany }
\email{steve.damelin@gmail.com}

\author{Kai Diethelm} 
\address{Fakultät Angewandte Natur- und Geisteswissenschaften and Institute of Digital Engineering, 
Technische Hochschule Würzburg-Schweinfurt, Ignaz-Schön-Str.\ 11,
97421 Schweinfurt, Germany}
\email{kai.diethelm@thws.de}

\title[Cauchy Integrals with Exponential Weights on Finite Intervals]{Weighted Singular Cauchy Integrals with Exponential Weights on Finite Intervals}
\date{\today}

\begin{abstract}
This paper discusses analytical properties of and approximation methods for a class of weighted singular Cauchy integrals with exponential weights $w:=\exp(-Q)$ with finite moments and with smooth external fields $Q:(c,d)\to [0,\infty)$, $c<0<d$, with varying smooth convex rate of  increase as $x\to c+,d-$. 
Here, the interval $(c,d)$ is finite. Our analysis relies in part on weighted polynomial interpolation at the zeros of orthonormal polynomials
with respect to $w^2$. We also study bounds for a class of functions of the second kind for $w^2$ and their derivatives.
\end{abstract}
 
\maketitle 

\bigskip

% \tableofcontents

\setcounter{equation}{0}
\section{Introduction}
\label{sec:intro}

Let $I:=(c,d)$ be a finite interval with $c<0<d$ and let $Q : I \to [0,\infty)$ belong to a class of continuously differentiable functions where $Q(x)$ may exhibit a varying smooth convex rate of increase as $x\to c+$ or $x \to d-$. For a class of exponential weight functions $w := \exp(-Q) : I \to \mathbb R$ with finite moments, we investigate the weighted Cauchy principal value integral
\begin{eqnarray*} 
    H_{w^2}[f;x] \! &:=& \! \cpv_{I} w^2(t) \frac{f(t)}{t-x} dt \\ 
    &=& \! \lim_{\varepsilon \to 0+} 
            \left(
              \intop_{c}^{x-\varepsilon} w^2(t) \frac{f(t)}{t-x} dt + \intop_{x+\varepsilon}^{d} w^2(t) \frac{f(t)}{t-x} dt +  \int_{x-\varepsilon}^{x+\varepsilon} w^2(t) \frac{f(t)}{t-x} dt \right)
  \end{eqnarray*}
with respect to its analytical properties.

Here, $x\in I$ is arbitrary but fixed and $f:I\to \mathbb R$ belongs to a class of functions for which in particular $H_{w^2}[f;x]$ is finite. When we say $w$ has finite moments, we mean that $\int_{I}x^nw^2(x)<\infty$, for $n=0,1,2,...$. 
Notice that the numerator in the integrand of the operator
$H_{w^2}[f; x]$ is $f w^2$.%

In a series of papers \cite{DD1,DD2,DD3,DD4,DD5}, the authors studied the properties of such integrals and associated approximation methods for a class of exponential weights $w:=\exp(-Q)$ with finite moments and with external fields $Q:\mathbb R\to [0,\infty)$ belonging to a class of continuously differentiable functions  with  smooth polynomial rate of increase for large argument. An example of such an external field $Q$ studied is $|x|^{\alpha}$ where $\alpha>1$.
%\newline

In this paper, we extend the results of \cite{DD5} to a class of exponential weight functions $w=\exp(-Q)$ with finite moments and with external fields $Q:I \to [0,\infty)$ with $I$ finite, continuously differentiable with certain convex increase for $x\to c+$ and $x \to d-$. In particular, this class of external fields $Q$ studied 
need not be even (a weak condition on $Q$) and may allow for considerable varying convex rates of increase  for example of faster than smooth polynomial increase as $x\to c+$ and $x \to d-$.  Two important examples \cite{LL,Lub} of admissible external fields $Q$ would be the following:
\begin{itemize}
\item
 For some $\beta\geq \alpha>0$,
\begin{equation*}
Q_{1,\alpha,\beta}(x):=
  \begin{cases}
	  (1-x^2)^{-\alpha}-1, & x \in [0,1) \\
	  (1-x^2)^{-\beta}-1, & x \in (-1,0).
        \end{cases}
\end{equation*}
\item For some $\beta,\alpha>0$ and  $k\geq \ell\geq 1$,
\begin{equation*}
Q_{2,\alpha,\beta,\ell,k}(x):=
        \begin{cases}
	  \exp_l((1-x^2)^{-\alpha})-\exp_l(1), & x \in [0,1) \\
	  \exp_k((1-x^2)^{-\beta})-\exp_k(1), & x \in (-1,0)
        \end{cases}
\end{equation*}
(Here, if $k=\ell$, we assume that $\beta\geq \alpha$).
\end{itemize}

Here, for $x\in \mathbb R$, $\exp_{0}(x):=x$ and for $j\geq 1$, $\exp_j(x):=\exp(\exp_{j-1}(x))$ is the $j$th iterated exponential. 
Associated weigtht functions of the form $w := \exp(-Q_{1,\alpha,\beta})$ or $w := \exp(-Q_{2,\alpha,\beta,\ell,k})$ are historically  often called Pollaczek weights. See \cite{LL,Lub} and the many references cited therein. The assumptions $\beta \ge \alpha$ for $Q_{1,\alpha,\beta}$ and $k \ge \ell$ and  $\beta\geq \alpha$ if $k = \ell$ for $Q_{2, \alpha, \beta, \ell, k}$ are traditionally imposed in the theory of such weight functions to avoid technical case distinctions in the proofs. It is clear that they could be removed, if desired, with the help of symmetry arguments.

\subsection{A note on notation and constants}

Throughout, $|\cdot|$ is the Euclidean metric on $\mathbb R$. $\mathcal{P}_n$ will denote the class of polynomials of degree at most $n\geq 1$.  $\| \cdot \|_{L_{p}}$, $0< p\leq \infty$, will denote the usual $L_p$ function space norm. Sometimes we will write the shorthand form $\| \cdot \|_p$ when the context is clear.
For $\gamma > 0$, we identify the space $\mathrm{Lip}(\gamma)$ as the space of functions $f:I\to \mathbb R$ for which $f$ is Lipschitz of order $\gamma$.
$C, C_1, C_2, \ldots$ will denote positive constants independent of $n,x$ and may take on different values at different times.
The context will be clear. Function and operator notation (for example $f,H$) may also denote different or the same function/operator at different times. The context will be clear. When we write for a function, $f(\cdot)$, constant $C(\cdot)$ or operator $H(\cdot)$, we mean that the function/constant/operator depends on the indicated quantity. Dependence on several quantities follows a similar convention.
Finally, for non zero real sequences $\alpha_n$ and $\beta_n$, we write $\alpha_n=O(\beta_n)$ if there exists a constant $C>0$ so that uniformly in all other parameters that $\alpha_n$ and $\beta_n$ may depend on, $\frac{\alpha_n}{\beta_n}\leq C$, $\alpha_n=o(\beta_n)$ if $\frac{\alpha_n}{\beta_n}\to 0$, $n\to \infty$
and $\alpha_n\sim\beta_n$ if $\alpha_n=O(\beta_n)$ and $\beta_n=O(\alpha_n)$. Similar notation holds for sequences of functions or operators.

\setcounter{equation}{0}
\section{The class of weights, $a_t$, $a_{-t}$ and some further important quantities}
\label{sec:at}

In this section, we introduce our class of weights and introduce some important quantities needed to move forward, including critical functions denoted by $a_t$ and $a_{-t}$ which we use throughout. 

\subsection{The class of admissible weights}

Motivated by the external fields $Q_{1,\alpha,\beta}$ and $Q_{2,\alpha,\beta,\ell,k}$ defined above, we define our class of weights \cite{LL, Lub}.  
To formulate our definition, we shall say that a function $f :(a,b)\rightarrow [0,\infty)$
is quasi-increasing if there exists $C > 0$ such that $f(x) \le C f(y)$ whenever $a < x\leq  y<b$.
The concept quasi-decreasing is defined similarly.

Following is now our class of weights:

\begin{definition}\label{Definition 1.1}
  Let $Q:I \rightarrow [0,\infty)$ satisfy the following properties:
  \begin{enumerate}
  \item[(a)] $Q'(x)$ is continuous in $I$, with $Q(0)=0$. 
  \item[(b)] $Q''$ exists and is positive in $I\backslash\left\{0\right\} $.  $Q'$ is non decreasing in $I$.
  \item[(c)]
    \[
      \lim_{x\rightarrow c+} Q(x) = \lim_{x\to d-} Q(x) = \infty.
    \]
  \item[(d)] The function
    \begin{equation*}
      T : I \setminus \{ 0 \} \to \mathbb R, x \mapsto \frac{xQ'(x)}{Q(x)}, 
    \end{equation*}
    satisfies
    \begin{equation*}
      T(x) \ge C > 1, \quad  x \in I\setminus \{ 0 \},
    \end{equation*}
    and is quasi-increasing in $(0, d)$ and quasi-decreasing in $(c,0)$.
\item[(e)]  For a.e.\ $x \in I\backslash\{0\} $, 
\[
Q''(x) Q(x) \le C_1 (Q'(x))^2
\]
 and there exists a compact subinterval $J$ of $I$ and $C_2>0$ so that for a.e.\ $x \in I\setminus \{J\}$,
\[
Q''(x) Q(x) \geq C_2 (Q'(x))^2.
\]
Also, assume that \(\vert{}Q'(x) w^{1/2}(x)\vert{} \leq C\) uniformly on $I$. 
\item[(f)] There exists $\varepsilon_0\in(0,1)$ such that for $y\in I\backslash\{0\}$,
    \begin{equation*}
      T(y) \sim T \left( y \left| 1 - \frac{\varepsilon_0}{T(y)} \right| \right).
    \end{equation*}
\item[(g)] There exist $C$, $\varepsilon_1 > 0$ such that
    \begin{equation*}
      \int_{x-\frac{\varepsilon_1 |x|}{T(x)}}^x \frac{|Q'(s)-Q'(x)|}{|s-x|^{3/2}} ds
      \le C |Q'(x)| \sqrt{\frac{T(x)}{|x|}},  \quad x \in I \setminus \{ 0 \}.
    \end{equation*}
\item[(h)] For every $\varepsilon>0$, there exists $\delta>0$ such that for every $x\in I\backslash\{0\}$,
\begin{equation*}
 \int_{x-\frac{\delta |x|}{T(x)}}^{x+\frac{\delta |x|}{T(x)}} \frac{|Q'(s)-Q'(x)|}{|s-x|^{3/2}} ds
      \le \varepsilon |Q'(x)| \sqrt{\frac{T(x)}{|x|}}.
\end{equation*}
\item[(i)] There exist $C, \varepsilon_1>0$ such that for every $x\in I\backslash\{0\}$,
\begin{equation*}
 \int_{x-\frac{\varepsilon_1 |x|}{T(x)}}^{x+\frac{\varepsilon_1 |x|}{T(x)}} \frac{|Q'(s)-Q'(x)|}{s-x} ds
      \le C|Q'(x)|.
\end{equation*}
\item[(j)] For every $\varepsilon>0$, there exists $\delta>0$ such that for every $x\in I\backslash\{0\}$,
\begin{equation*}
 \int_{x-\frac{\delta|x|}{T(x)}}^{x+\frac{\delta|x|}{T(x)}} \frac{|Q'(s)-Q'(x)|}{s-x} ds
      \le \varepsilon |Q'(x)|.
\end{equation*}
  \end{enumerate}
 Then we say that $w=\exp(-Q)$ is an admissible weight with external field $Q$. 
\end{definition}

Let us illustrate Definition \ref{Definition 1.1}  using the examples of $Q_{1,\alpha,\beta}$ and $Q_{2,\alpha,\beta,\ell,k}$ from Section \ref{sec:intro}. 

\subsubsection{The Pollaczek type external field $Q_{1,\alpha,\beta}$ on $(-1,1)$.}

Here, a straightforward calculation shows that $T$ grows without bound as $x\to \pm 1$. Notice that $T$ growing without bound as
$x\to\pm 1$ forces $Q_{1, \alpha,\beta}$ to be of faster than smooth polynomial growth as $x\to \pm 1$.
Indeed, it is straightforward to check that if $1/2\leq |x|\leq 1$, $T(x)\sim \frac{1}{1-x^2}$. Note that this shows if $\alpha,\beta<1$, $T$ may grow faster than $Q$ as $x\to 1-$. 
The full conditions (a,b,c,d,e,f,g,h,i,j) are  straightforward to check.

\subsubsection{The Pollaczek type external field $Q_{2,\alpha,\beta,\ell,k}$ on $(-1,1)$.}

Here, a straightforward calculation shows that $T$ grows without bound as $x\to \pm 1$. Notice that $T$ growing without bound as
$x\to\pm 1$ forces $Q_{2, \alpha,\beta,\ell,k}$ to be of faster than smooth polynomial growth as $x\to \pm 1$.
Indeed, it is straightforward to check that  if $\ell \geq 1$ and $x>0$, 
\[
T(x)=\frac{2\alpha x^2}{(1-x^2)^{\alpha+1}}\left[\prod_{j=1}^{\ell-1}\exp_j((1-x^2)^{-\alpha})\right]\frac{\exp_\ell((1-x^2)^{-\alpha})}
{\exp_\ell((1-x^2)^{-\alpha})-\exp_\ell(1)}
\]
so that $T(x)\to 2$ as $x\to 0+$ while
\[
T(x)=\frac{2\alpha}{(1-x^2)^{\alpha+1}}\left[\prod_{j=1}^{\ell-1}\exp_j ((1-x^2)^{-\alpha})\right](1+o(1)), \quad x\to 1- 
\]
 with a similar expression holding for $x<0$. The full conditions (a,b,c,d,e,f,g,h,i,j) are straightforward to check.

\subsection{The quantities $a_t$ and $a_{-t}$}

\begin{definition}[cf.\ \cite{Deift,LL,Lub,Mh}]
	\label{def:at}
  Given an admissible weight $w$ with external field $Q$ and some $t > 0$, we define the quantities $a_t > 0$ and $a_{-t} < 0$
  as the unique solutions to the equations
  \begin{subequations} \label{1.1}
  \begin{eqnarray} 
    t & = & \frac{1}{\pi} \int_{a_{-t}}^{a_t} \frac{x Q'(x)}{\sqrt{(x-a_{-t})(a_t-x)}} dx, \\ 
    0 & = & \frac{1}{\pi} \int_{a_{-t}}^{a_t} \frac{Q'(x)}{\sqrt{(x-a_{-t})(a_t-x)}} dx.
  \end{eqnarray}
  \end{subequations}
\end{definition}

\begin{remark}
	\label{rem:at-even}
 In the special case where $Q$ is even, the uniqueness of $a_{\pm t}$ forces
 $a_{-t} = -a_t$ for all $t > 0$. In this case, $a_t$ is the unique positive solution of the equation
  \[
     t = \frac 2 \pi \int_0^1 \frac{a_t u Q'(a_t u)}{\sqrt{1-u^2}} du.
  \]
\end{remark}

We use the notation
%\[
  %\Delta_t := [a_{-t}, a_t], \quad
  %\beta_t := \frac 1 2 (a_t + a_{-t}) \quad 
  %\mbox{ and } \quad
  $\delta_t := \frac 1 2 (a_t + |a_{-t}|)$.
%\]
%and define
%\begin{equation*}
  %\varphi_n(x) :=
  %\begin{cases}
    %\displaystyle
    %\frac{|x-a_{-2n}| \cdot |a_{2n}-x|}{\sqrt{(|x-a_{-n}| + |a_{-n}| \eta_{-n})(|x-a_{n}| + |a_{n}| \eta_{n})}},
       %                & x \in \Delta_n,\\
    %\varphi_n(a_n), & x > a_n,\\
    %\varphi_n(a_{-n}), & x < a_{-n}
  %\end{cases}
%\end{equation*}
%where
%\begin{equation}\label{eta}
  %\eta_{\pm n} := \left( n T(a_{\pm n}) \sqrt{\frac{|a_{\pm n}|}{\delta_n}} \right)^{-2/3}.
%\end{equation}

For admissible external fields $Q$, $a_{\pm t}$ are uniquely defined and $a_t$ is an increasing function of $t\in \mathbb R$ with
$\lim_{t\to -\infty}a_t=c$ and $\lim_{t\to \infty}a_t=d$ \cite[eq.~(1.55)]{LL}. 

\begin{example}
\begin{itemize}
\item[(a)] Consider the external field $Q_{1,\alpha,\beta}$ on $(-1,1)$. Here we have as $n\to \infty$ the following:
\[
1-a_n\sim n^{-1 /(\alpha+1/2)},  \quad 1+a_{-n}\sim n^{-1/(\beta+1/2)}
\]
and
\[
T(a_n)\sim n^{1 /(\alpha+1/2)}, \quad T(a_{-n})\sim n^{1 /(\beta+1/2)}, \quad Q(a_{\pm n})\sim n\left(\frac{1}{T(a_{\pm n})}\right)^{1/2}.
\]
\item[(b)] Consider the external field $Q_{2,\alpha,\beta,\ell,k}$ on $(-1,1)$. Here we have as $n \to \infty$:
\[
1-a^{2}_n\sim (\log_{\ell}n)^{-1/\alpha}(1+o(1)), \quad 1-a^{2}_{-n}\sim (\log_{k}n)^{-1/\beta}(1+o(1)).\]
\[
T(a_n)\sim (\log_{\ell}n)^{1+1/\alpha}\prod_{j=1}^{l-1}\log_{j}n, \quad T(a_{-n})\sim (\log_{\ell}n)^{1+1/\beta}\prod_{j=1}^{k-1}\log_{j}n.\]
Also, for $n\geq 1$: \[Q(a_n)\sim n\left(\frac{1}{T(a_n)}\right)^{1/2},\quad Q(a_{-n})\sim n\left(\frac{|a_{-n}|}{a_nT(a_{-n})}\right)^{1/2}.\]
\end{itemize}

\end{example}

The precise interpretations of the expressions $a_{t}$ and $a_{-t}$ for $t>0$ arise from logarithmic potential theory where they are in fact scaled endpoints of the support of a minimizer for a certain weighted variational problem in the complex plane.
(Hence the term external field for $Q$.) When $Q$ is convex, the support of the minimizer is one interval and when $Q$ is in addition even,  $a_{-t}=-a_t$ holds for every $t>0$,
cf.\ \cite{Deift,LL,Lub,Mh}.  We shall use the important identity (and its $L_p$ cousins for different $0<p<\infty$)  
\[
	\|P_n w\|_{L_{\infty}(I)} = \|P_n w\|_{L_{\infty}[a_{-n},a_n]}
\] 
valid for every polynomial $P\in \mathcal{P}_n$, $n \geq 1$. In the case when $w$ is even, $a_n$, $n\geq 1$, is asymptotically the smallest number for which this identity holds \cite{LL,Lub,Mh}. 
This identity is useful in the sense that it can be used to get an intuitive idea of the growth of $a_{n}$ and $a_{-n}$ for large $n$ for different admissible weights $w$, for example for the admissible weights 
$w_{1,\alpha,\beta}$ and $w_{2,\alpha,\beta,\ell,k}$.

\setcounter{equation}{0}
\section{Important Quantities and Main Result}

Let $w$ be admissible. Then we can construct orthonormal polynomials $p_n(x)=p_n(w^2,x)$ of degree $n = 0, 1, 2, \ldots$ for $w^2(x)$ satisfying 
\begin{equation}
	\label{eq:onp}
   \int_{I} p_n(x) p_m(x) w^2(x) dx = \delta_{mn}.
\end{equation}

Here for $m,n\geq 0$, $\delta_{mn}$ takes the value $1$ when $m=n$ and $0$ otherwise.

The zeros $x_{j,n}$, $j = 1, 2, \ldots, n$, 
of $p_n$ above will serve as the nodes of certain interpolatory quadrature formulas $Q_n$ which are therefore defined by
\begin{equation}\label{w_jn}
  Q_n[f;x] = \sum_{j=1}^n \zeta_{jn}(x) f(x_{j,n})
\end{equation}
and where the weights $\zeta_{jn}(\cdot)$ are chosen such that the quadrature error $R_n$ satisfies
\[
  R_n[f;x] := H_{w^2}[f;x] - Q_n[f;x] = 0
\]
for every $x\in I$ and every $f \in \mathcal{P}_{n-1}$.
In other words,
\begin{equation}
	\label{eq:qf-hl}
  Q_n[f;x] = H_{w^2}[L_n[f];x]
\end{equation}
where $L_n[f]$ is the Lagrange interpolation polynomial for the function $f$ with nodes $x_{j,n}$.
Let
\[
  E_n\left[f\right]_{w,\infty} := \inf_{P\in \mathcal{P}_n} \left \| \left( f - P \right) w \right \|_{L_{\infty}(I)}
\]
be the error of best weighted polynomial approximation of a given $f$ with respect to the weight function $w$.

We shall prove the following error bound for this numerical approximation scheme for the singular integral:

\begin{theorem}\label{Theorem 3.1}
 Let $w$ be admissible on $I$ and let $\xi \in (0,1)$ be fixed.  Let  \(\operatorname{Lip}(\gamma, w)\) denotes the weighted Lipschitz space of order $\gamma > 0$ on $I$ that is, \(fw \in L_{\infty}(I)\), and
there exist constants $C > 0$ and $\delta_0>0$  such that for all $x, t\in I$ with \(\vert{}t - x\vert{} \leq \delta_0\) 
\(\left|{}(f(t)-f(x))w(t)\right|{}\le C|{}t-x|{}^{\gamma }\).
  Consider a sequence $\mu_n:=(\mu_n)_{n=1}^{\infty}$ which converges to $0$ as $n \to \infty$ and satisfies
  $0 < \mu_n \le \min \{(d-a_n) \eta_n, (a_{-n}-c)\eta_{-n} \}$ for each $n\geq 1$ where \(\eta_n := \left(n T(a_n) \sqrt{d - a_n}\right)^{-2/3}\) and \(\eta_{-n} := \left(n T(a_{-n}) \sqrt{a_{-n} - c}\right)^{-2/3}\).  
  Let $x \in I$ and let $f\in \mathrm{Lip}(\gamma, w)$. Then uniformly for $n$ large enough,
  \begin{equation*}
    |{}R_{n}[f;x]|{}\le C\left[\left(1+n^{-2}w^{-1}(x)\right)\log n+\gamma _{n}(x)\right]E_{n-1}[f]_{w,\infty }
  \end{equation*}
  where, writing \(M_n := \max\left\{ \frac{T(a_n)}{d - a_n}, \, \frac{T(a_{-n})}{a_{-n} - c} \right\}\), we have
\[
	\gamma _{n}(x)
	=\mu _{n}^{-1}M_{n}^{1/4}\log n+\mu _{n}\times 
		\begin{cases}
			\tilde{A}_{n},&a_{n}-C(d-a_{n})\eta _{n}\le x\le \frac{d+a_{n}}{2},\\ 
			\tilde{B}_{n},&a_{\xi n}\le x\le a_{n}-C(d-a_{n})\eta _{n},\\ 
			\tilde{C}_{n},&a_{-\xi n}\le x\le a_{\xi n},\\ 
			\tilde{D}_{n},&a_{-n}+C(a_{-n}-c)\eta _{-n}\le x\le a_{-\xi n}, \\
			\tilde{E}_{n},&\frac{c+a_{-n}}{2}\le x\le a_{-n}+C(a_{-n}-c)\eta _{-n},\\ 
			0,&\text{otherwise},
		\end{cases}
\]
with:
\begin{itemize}
\item \(\tilde{A}_n = n^{5/6} (d - a_n)^{-5/6} T^{5/6}(a_n) M_n^{1/2}\),
\item \(\tilde{B}_n = n (d - a_n)^{-3/4} T^{3/4}(a_n) M_n^{1/2}\),
\item \(\tilde{C}_n = n^{7/6} M_n^{2/3} \log n\),
\item \(\tilde{D}_n = n (a_{-n} - c)^{-3/4} T^{3/4}(a_{-n}) M_n^{1/2}\),
\item \(\tilde{E}_n = n^{5/6} (a_{-n} - c)^{-5/6} T^{5/6}(a_{-n}) M_n^{1/2}\).
\end{itemize}
\end{theorem}

\begin{remark}

Straightforward calculations \cite{LL} yield the following properties uniformly for $n$ large enough.
\medskip

\begin{itemize}
\item For $Q_{1,\alpha,\beta}$ on $(-1,1)$.  
\begin{itemize}
\item[(a)] $T(a_n)\sim n^{\frac{1}{\alpha+1/2}}$. 
\item[(b)] $T(a_{-n})\sim n^{\frac{1}{\beta+1/2}}$.
\item[(c)] $1-a_n\sim n^{-\left(\frac{1}{\alpha+1/2}\right)}$.
\item[(d)] $1+a_{-n}\sim n^{-\left(\frac{1}{\beta+1/2}\right)}$.
\item[(e)] $\delta_n\sim a_n$.
\item[(f)]  \(\eta_n \sim \left(n^{\frac{2\alpha + 2}{2\alpha + 1}}\right)^{-2/3}\)
\item[(g)]  \(\eta_{-n} \sim \left(n^{\frac{2\beta + 2}{2\beta + 1}}\right)^{-2/3}\). 
\item[(h)] $M_n \sim n^{4/(1 + 2 \min\{ \alpha, \beta\})}$. 
\end{itemize}
\item For $Q_{2,\alpha,\beta,\ell,k}$ on $(-1,1)$. 
\begin{itemize}
\item[(a)] $T(a_n)\sim (\log_{\ell}n)^{1+1/\alpha}\prod_{j=1}^{\ell-1}\log_{j}n$.
\item[(b)] $T(a_{-n})\sim (\log_{\ell}n)^{1+1/\beta}\prod_{j=1}^{k-1}\log_{j}n.$
\item[(c)] $1-a^{2}_n\sim (\log_{\ell}n)^{-1/\alpha}.$
\item[(d)] $1-a^{2}_{-n}\sim (\log_{k}n)^{-1/\beta}.$
\item[(e)] $\delta_n\sim a_n$.
\item[(f)] \(\eta_n \sim \left(n (\log_\ell n)^{1 + \frac{1}{2\alpha}} \prod_{j=1}^{\ell - 1} \log_j n\right)^{-2/3}\) 
\item[(g)] \(\eta_{-n} \sim \left(n (\log_k n)^{1 + \frac{1}{2\beta}} \prod_{j=1}^{k - 1} \log_j n\right)^{-2/3}\)
\item[(h)] $M_n \sim \max \{ (\log_{\ell}n)^{1+2/\alpha}\prod_{j=1}^{\ell-1}\log_{j}n, 
	(\log_{k}n)^{1+2/\beta}\prod_{j=1}^{k-1}\log_{j}n  \}$. 
\end{itemize}
\end{itemize}
\end{remark}

We shall now investigate the behaviour of some of the quantities that occur in the statement of Theorem \ref{Theorem 3.1}. 
This will give the reader an idea how the definitions are motivated and what properties we need to exploit in the proof.
The proof of Theorem \ref{Theorem 3.1} itself will be given in Section \ref{sec:mainproof}.

\begin{remark}
{\bf Optimal Choice of \(\mu _{n}\) (Balancing \(\mu _{n}^{-1}\) and \(\mu _{n}\))}:

To minimize \(\gamma_n(x)\) in each regime, we equate the two terms \(\mu_n^{-1} M_n^{1/4} \log n \sim \mu_n K_n\), which yields the ideal balancing choice \(\mu_n^* = \left(\frac{M_n^{1/4} \log n}{K_n}\right)^{1/2}\), provided \(\mu _{n}^{*}\) satisfies the admissibility ceiling \(\mu_n^* \leq \min\{(d - a_n)\eta_n, (a_{-n} - c)\eta_{-n}\}\).
\medskip

Let us check the ceiling \(\min\{(d - a_n)\eta_n, (a_{-n} - c)\eta_{-n}\}\):

Since \(\eta_n = \left(n T(a_n) \sqrt{d - a_n}\right)^{-2/3}\), we have:
\((d-a_{n})\eta _{n}=n^{-2/3}\left(\frac{d-a_{n}}{T(a_{n})}\right)^{2/3}\) and \((a_{-n}-c)\eta _{-n}=n^{-2/3}\left(\frac{a_{-n}-c}{T(a_{-n})}\right)^{2/3}.\)
Taking the minimum over both endpoints simply replaces the individual ratios by \(M_{n}^{-1}\):
\(\min \left\{(d-a_{n})\eta _{n},\,(a_{-n}-c)\eta _{-n}\right\}=n^{-2/3}M_{n}^{-2/3}.\)
\medskip

Now we test whether \(\mu _{n}^{*}\) stays below \(n^{-2/3} M_n^{-2/3}\) in each regime:
\medskip

{\bf A. Bulk Interior Regime (\(a_{-\xi n} \leq x \leq a_{\xi n}\))}:
\begin{itemize}
\item[(a)] Set \(\mu_n^* := \left( \frac{M_n^{1/4} \log n}{\tilde{C}_n} \right)^{1/2} = \left( \frac{M_n^{1/4} \log n}{n^{7/6} M_n^{2/3} \log n} \right)^{1/2} = n^{-7/12} M_n^{-5/24}\).
\item[(b)] We readily check if the following holds: Is \(n^{-7/12} M_n^{-5/24} \leq n^{-2/3} M_n^{-2/3}\)?  Indeed, 
rearranging gives \(n^{1/12} M_n^{11/24} \geq 1\), which always holds for \(n\) large enough because \(M_n \to \infty\).
\item[(c)] Resulting \(\gamma_n(x)\) on \([a_{-\xi n}, a_{\xi n}]\):
\[ \gamma _{n}(x)\le C\left(M_{n}^{1/4}\log n\cdot {\tilde C}_{n}\right)^{1/2}=C\,n^{7/12}M_{n}^{11/24}\log n.\]
\end{itemize}
\medskip

{\bf B. Turning-Point Layer (\(x \approx a_n\), symmetric case \(d - a_n \sim a_{-n} - c\))}:
\begin{itemize}
\item[(a)] Suppose for clarity that \(Q\) is symmetric on \((-1, 1)\) (so \(M_n = \frac{T(a_n)}{1 - a_n}\) and \(\tilde{A}_n = n^{5/6} M_n^{4/3}\)).
\item[(b)]  Setting \(\mu_n^* := \left( \frac{M_n^{1/4} \log n}{\tilde{A}_n} \right)^{1/2} = n^{-5/12} M_n^{-13/24} (\log n)^{1/2}\).
\item[(c)] Let us readily check the ceiling: Comparing \(n^{-5/12} M_n^{-13/24} (\log n)^{1/2}\) against \(n^{-2/3} M_n^{-2/3}\) shows that:
\(\frac{\mu _{n}^{*}}{n^{-2/3}M_{n}^{-2/3}}=n^{1/4}M_{n}^{1/8}(\log n)^{1/2}\rightarrow \infty .\)
Here \(\mu _{n}^{*}\) exceeds the ceiling.  Thus we are forced to choose the maximum allowed value \(\mu_n = n^{-2/3} M_n^{-2/3}\).
\item[(d)] Resulting \(\gamma_n(x)\) near \(a_{n}\): Substituting \(\mu_n = n^{-2/3} M_n^{-2/3}\) into \(\mu_n^{-1} M_n^{1/4} \log n + \mu_n \tilde{A}_n\) yields
\[
\gamma _{n}(x)\le C\left(n^{2/3}M_{n}^{11/12}\log n+n^{1/6}M_{n}^{2/3}\right)\le C\,n^{2/3}M_{n}^{11/12}\log n.
\]
\end{itemize}
\medskip

{\bf C. Intermediate Layer (\(a_{\xi n} \leq x \leq a_n - C(1 - a_n)\eta_n\), symmetric case)}:
\begin{itemize}
\item[(a)] Here \(\tilde{B}_n = n M_n^{5/4}\), and again \(\mu _{n}^{*}\) exceeds the ceiling \(n^{-2/3} M_n^{-2/3}\), so we choose \(\mu_n = n^{-2/3} M_n^{-2/3}\) and obtain
\[\gamma _{n}(x)\le C\left(n^{2/3}M_{n}^{11/12}\log n+n^{1/3}M_{n}^{7/12}\right)\le C\,n^{2/3}M_{n}^{11/12}\log n.\]
\end{itemize}
\medskip

{\bf D. Outer Boundary Layer (\(x \in \left(-1, \frac{-1 + a_{-n}}{2}\right] \cup \left[\frac{1 + a_n}{2}, 1\right)\))}:
\begin{itemize}
\item[(a)] The index set \(\{j : \vert{}x - x_{j,n}\vert{} \leq \mu_n\}\) is empty---there are simply no quadrature nodes \(x_{j,n}\) within distance \(\mu _{n}\) of \(x\), so the local sum, i.e.\ the sum that extends over this index set, is $0$. Therefore, we take \(\mu_n = n^{-2/3} M_n^{-2/3}\) 
to minimize \(\mu_n^{-1} M_n^{1/4} \log n\):
\[\gamma _{n}(x)\le C\,n^{2/3}M_{n}^{11/12}\log n.\]
\end{itemize}

\end{remark}

\begin{remark}
{\bf Concrete Explicit Rate for a Pollaczek-Type Weight on \((-1, 1)\):}
Consider \(w(x) = \exp\left(-(1 - x^2)^{-\alpha}\right)\) on \((-1, 1)\) with \(\alpha > 0\).
 \(1-a_{n}\sim n^{-\frac{2}{2\alpha +1}}\implies M_{n}=\frac{T(a_{n})}{1-a_{n}}\sim n^{\frac{2}{2\alpha +1}}.\)
Plugging \(M_n \sim n^{\frac{2}{2\alpha + 1}}\) into our optimized \(\gamma_n(x)\) bounds gives the explicit algebraic growth factors in \(n\):
\medskip

{\bf Region of \(x \in (-1, 1)\)	Optimized \(\gamma_n(x)\) Formula	Explicit Rate for \(Q(x) = (1 - x^2)^{-\alpha}\)}:
\begin{itemize}
\item[(a)] Interior (\(\vert{}x\vert{} \leq a_{\xi n}\)): 
\[\gamma_n(x) \le n^{7/12} M_n^{11/24} \log n = n^{\frac{7}{12} + \frac{11}{12(2\alpha + 1)}} \log n . \]
\item[(b)] Near turning point / edge (\(\vert{}x\vert{} > a_{\xi n}\)):
\[ \gamma_n(x) \le n^{2/3} M_n^{11/12} \log n = n^{\frac{2}{3} + \frac{11}{6(2\alpha + 1)}} \log n .\]
\end{itemize}
\end{remark}

\begin{remark}
Remark on $E_{n-1}[f]_{w,\infty }$. In \cite{Lub1,Lub2}, exact rates of approximation are obtained for $E_{n-1}[f]_{w,\infty }$ for large enough $n$
on $[-1,1]$ for a subclass of admissible symmetric weights $w$. 
In the case when $||f'W||_{L_{\infty}(-1,1)}$ is finite and $w$ is a symmetric Pollaczek weight such as, for example,  $w_{1,\alpha,\alpha}$ or $w_{2,\alpha,\alpha,k,k}$, then the rate of approximation is $O(1/n)$. When $Q$ is admissible, the recent results of \cite{DD6} show that $E_{n-1}[f]_{w,\infty }$ tends to zero for large $n$. This applies for example to the non symmetric Pollaczek weights $w_{1,\alpha,\beta}$ and $w_{2,\alpha,\beta,\ell,k}$. 
\end{remark}

\setcounter{equation}{0}
\section{Functions of the second kind}

In this section, we study bounds on functions of the second kind for our weight functions, defined for $n \in \mathbb N$ 
in terms of the associated orthonormal polynomials $p_n$ by (cf.\ \cite{CDLM,DD1,DD2,DD3,DD4,DD5})
\[
  q_n : I \to \mathbb R, \quad x \mapsto \cpv_{I} w^2(t) \frac{p_n(t)}{t-x} dt,
\]
and their derivatives.
 
\medskip

We begin with:

\begin{theorem}
\label{thm:4.1}
Let \(w = \exp(-Q)\) be an admissible exponential weight on \((c, d)\) (with \(0 \in (c, d)\)) and let \(\xi \in (0, 1)\) be fixed. 
Let \(M_{n}:=\max \left\{\frac{T(a_{n})}{d-a_{n}},\,\frac{T(a_{-n})}{a_{-n}-c}\right\}\), \(h_{n}:=nM_{n}^{1/2}\) and \(k_{n}:=n^{1/6}M_{n}^{1/6}\).
Then there exists a constant \(C > 0\), independent of \(n\) and \(x\), such that for all \(n\) sufficiently large,
\[
	|q_{n}^{\prime }(x)| 
		\le C\times 
			\begin{cases} 
			n^{7/6}M_{n}^{2/3}\log h_{n}, & a_{-\xi n}\le x\le a_{\xi n},\\ 
			n(d-a_{n})^{-1}T(a_{n})M_{n}^{1/2}, & a_{\xi n}\le x<d,\\ 
			n(a_{-n}-c)^{-1}T(a_{-n})M_{n}^{1/2}, & c<x\le a_{-\xi n}.
			\end{cases}
\]
\end{theorem}

\begin{proof}
We prove, in fact, the slightly stronger estimates
\begin{equation}\label{eq:qnprime-global}
\|q_n'\|_{L_\infty(I)}\le C h_n k_n\log h_n
\end{equation}
and
\begin{equation}\label{eq:qnprime-outer}
\begin{split}
 |q_n'(x)|&\le C h_n T(a_n),\qquad a_{\xi n}\le x<d,\\
 |q_n'(x)|&\le C h_n T(a_{-n}),\qquad c<x\le a_{-\xi n}.
\end{split}
\end{equation}
All constants below may depend on the weight, the interval and, when
appropriate, on $\xi$, but not on $n$ or $x$.

\medskip
\noindent\textbf{Step 1. Growth estimates for the MRS numbers.}
Write $\Lambda>1$ for a lower bound for $T$ in Definition
\ref{Definition 1.1}(d), and write $C_0>0$ for the constant in the
upper inequality of part (e). Since $Q$ is strictly convex with its
minimum at $0$, $Q'(0)=0$, $Q'(x)>0$ for $x>0$ and $Q'(x)<0$ for $x<0$.

On each compact subinterval of $(0,d)$, the function $Q'$ is absolutely
continuous. To justify this under the stated hypotheses, note that $Q'$
is continuous, monotone and differentiable with a finite derivative at
every point of such a subinterval. A function differentiable everywhere
with finite derivative maps null sets to null sets: decompose its domain
into the countably many subsets on which its difference quotients are
bounded by an integer in a fixed sufficiently small neighbourhood,
and then subdivide into intervals of that size. On each resulting
subset its restriction is Lipschitz. The Banach--Zarecki theorem
therefore yields the asserted absolute continuity. The same argument
applies on compact subintervals of $(c,0)$.

Thus the a.e. differential inequality in Definition
\ref{Definition 1.1}(e) may be integrated. For $0<u<v<d$ it gives
\begin{equation}\label{eq:Qprime-ratio}
 \log\frac{Q'(v)}{Q'(u)}
 \le C_0\log\frac{Q(v)}{Q(u)},\qquad
 \frac{Q'(v)}{Q'(u)}
 \le \left(\frac{Q(v)}{Q(u)}\right)^{C_0}.
\end{equation}
In particular, for a suitable $A\ge 1$,
\begin{equation}\label{eq:Qprime-polynomial}
 Q'(x)\le C Q(x)^A\qquad (x>0,\ Q(x)\ge 1).
\end{equation}
The analogous statements on the negative half-interval follow by
applying the same argument to the reflected external field.

For $s>0$, let
\[
 d\nu_s(t)=\frac{dt}{\pi\sqrt{(t-a_{-s})(a_s-t)}},
 \qquad a_{-s}<t<a_s.
\]
This is a probability measure. The two defining equations
\eqref{1.1} give
\[
 J_s:=\int_0^{a_s}Q'(t)\,d\nu_s(t)
     =\int_{a_{-s}}^0 |Q'(t)|\,d\nu_s(t),
 \qquad
 s=\int_{a_{-s}}^{a_s}tQ'(t)\,d\nu_s(t).
\]
Consequently $s\le(d-c)J_s$. Conversely, splitting the first integral
defining $J_s$ at a fixed $u_0\in(0,d)$, for all sufficiently large $s$
we obtain
\[
 J_s\le Q'(u_0)+u_0^{-1}s\le Cs.
\]
It follows that $J_s\sim s$ and $Q'(a_s)\ge J_s\ge Cs$.
Similarly $|Q'(a_{-s})|\ge Cs$. By \eqref{eq:Qprime-polynomial}
and its reflected version, there is $\theta>0$ such that
\begin{equation}\label{eq:Q-mrs-growth}
 Q(a_s),\ Q(a_{-s})\ge Cs^\theta
\end{equation}
for all sufficiently large $s$.

An upper bound for the endpoint slopes is also needed. Put $u=a_s$
and $\ell=Q(u)/(2Q'(u))=u/(2T(u))$. Then $u-\ell>0$.
By convexity, $Q(t)\ge Q(u)/2$ for $u-\ell\le t\le u$.
Equation \eqref{eq:Qprime-ratio} gives
$Q'(t)\ge 2^{-C_0}Q'(u)$ on this interval. Since $I$ is bounded,
\[
 J_s\ge C Q'(u)\int_{u-\ell}^{u}(u-t)^{-1/2}\,dt
      \ge C\sqrt{Q(u)Q'(u)}.
\]
Combining this with $J_s\le Cs$ and $Q(a_s)\ge 1$ yields
\[
 Q'(a_s)\le Cs^2,\qquad |Q'(a_{-s})|\le Cs^2.
\]
For $v\in(u,d)$ chosen so that $Q(v)=2Q(u)$,
\eqref{eq:Qprime-ratio} and monotonicity imply
\[
 Q(u)=Q(v)-Q(u)\le Q'(v)(v-u)
 \le 2^{C_0}Q'(u)(v-u).
\]
Hence $d-u\ge C Q(u)/Q'(u)$. Reflecting the argument at the left
endpoint, we conclude that
\begin{equation}\label{eq:Mn-growth}
 \frac{T(a_n)}{d-a_n},\quad
 \frac{T(a_{-n})}{a_{-n}-c}\le C n^4,
 \qquad M_n\le Cn^4.
\end{equation}
Here we used $T(u)=uQ'(u)/Q(u)$ and the boundedness of $I$.
In particular, $h_n\le C n^3$, $k_n\le C n^{5/6}$ and
$\log h_n\sim\log n$, since $M_n$ is bounded below by a positive
constant. No assumption of the form $M_n=O(n^2)$ is required.

\medskip
\noindent\textbf{Step 2. Weighted polynomial estimates and regularity.}
Since $\delta_n\sim1$ and $|a_{\pm n}|$ are bounded below for large
$n$, the weighted Markov--Bernstein inequality
\cite[Corollary 10.2]{LL} and the supremum estimate
\cite[Theorem 1.18]{LL} give the following upper bounds, in the
notation of this theorem:
\begin{equation}\label{eq:second-kind-poly}
 \|P'w\|_{L_p(I)}\le C h_n\|Pw\|_{L_p(I)}
 \quad(P\in\mathcal P_n,\ p=1,\infty),\qquad
 \|p_nw\|_{L_\infty(I)}\le C k_n.
\end{equation}
Indeed, the factors involving $T(a_{\pm n})/|a_{\pm n}|$ in the
standard estimates are bounded by a constant times $M_n$ on a finite
interval. We only use upper bounds, not an asymptotic equivalence
between $\|p_nw\|_\infty$ and $k_n$.

We next establish the necessary regularity without imposing a bound
on $Q''w$ near the origin. Set $\sigma=\min\{\Lambda-1,1\}>0$ and
$V=Q'w^{1/2}$. Integrating $Q'(x)/Q(x)=T(x)/x\ge\Lambda/x$ on
the positive half-interval, and using quasi-increase of $T$ to
bound it above near $0$, gives
\[
 Q(x)\le C x^\Lambda,\qquad
 Q'(x)\le C x^{\Lambda-1},\qquad
 0\le Q''(x)\le C x^{\Lambda-2}\quad\hbox{a.e.}
\]
for sufficiently small $x>0$. For the last estimate we used
$Q''Q\le C_0(Q')^2$ and $Q'=TQ/x$. Reflection gives the corresponding
estimates on the left. Since the bound on $Q''$ is integrable at $0$,
local absolute continuity away from $0$ and continuity there show that
$Q'$ is absolutely continuous on compact subintervals containing $0$.
The resulting integral estimates show that $V$ is H\"older continuous
of order $\sigma$ near $0$.

Near either endpoint, \eqref{eq:Qprime-polynomial} and (e) imply
\[
 |Q'|\le C Q^A,\qquad |Q''|\le C Q^{2A-1}\quad\hbox{a.e.}
\]
Thus $V\to0$ at each endpoint, and
$V'=(Q''-\tfrac12(Q')^2)w^{1/2}$ is bounded a.e. near each endpoint.
By local absolute continuity, $V$ is Lipschitz there. On the remaining
compact portions away from $0$, the same conclusion follows from (e)
and positivity of $Q$. Extending $V$ by zero to $\mathbb R$, we obtain
\begin{equation}\label{eq:V-holder}
 \|V\|_{L_\infty(\mathbb R)}\le C,\qquad
 |V(t)-V(x)|\le C|t-x|^\sigma\quad(x,t\in\mathbb R).
\end{equation}

Set $\rho_n=p_nw^2$ on $I$, and extend it by zero to $\mathbb R$.
On $I$,
\[
 \rho_n'=p_n'w^2-2Q'p_nw^2
         =p_n'w^2-2V(p_nw^{3/2}).
\]
By \eqref{eq:second-kind-poly}, (e) and $0<w\le1$,
\begin{equation}\label{eq:rhoprimesqrtw}
 |\rho_n'(x)|\le C h_n k_n w^{1/2}(x),\qquad x\in I.
\end{equation}
Moreover, using $\|p_nw\|_{L_2(I)}=1$ and the boundedness of $I$,
\begin{equation}\label{eq:rho-prime-L1}
 \|\rho_n'\|_{L_1(I)}
 \le C\bigl(\|p_n'w\|_{L_1(I)}+\|p_nw\|_{L_1(I)}\bigr)
 \le C h_n.
\end{equation}
Both $\rho_n$ and $\rho_n'$ tend to zero at $c$ and $d$.
In particular, the zero extension of $\rho_n$ belongs to
$C^1(\mathbb R)$, with derivative given by the zero extension of
$\rho_n'$.

To estimate the modulus of continuity of that derivative, write
$U_n=p_n'w^2$ and $Z_n=p_nw^{3/2}$. Both functions vanish at
the endpoints. From \eqref{eq:second-kind-poly}, applied twice
when necessary, and (e),
\[
 \|U_n'\|_{L_\infty(I)}\le C h_n^2 k_n,\qquad
 \|Z_n'\|_{L_\infty(I)}\le C h_n k_n,\qquad
 \|Z_n\|_{L_\infty(I)}\le C k_n.
\]
The zero extensions of $U_n$ and $Z_n$ satisfy the same Lipschitz
bounds on $\mathbb R$. Combining them with \eqref{eq:V-holder}
in the identity $\rho_n'=U_n-2VZ_n$, we obtain
\begin{equation}\label{eq:rho-prime-holder}
 |\rho_n'(t)-\rho_n'(x)|
 \le C h_n^2 k_n |t-x|^\sigma,
 \qquad x,t\in\mathbb R,\quad |t-x|\le1.
\end{equation}

\medskip
\noindent\textbf{Step 3. Derivative representation and the global bound.}
With the zero extension used above, write
\[
 q_n(x)=\operatorname{p.v.}\int_{\mathbb R}
             \frac{\rho_n(x+u)}{u}\,du.
\]
For fixed $n$, truncate the integral symmetrically at $|u|=\varepsilon$.
The truncated integral is differentiable in $x$ with derivative
\[
 \int_{|u|>\varepsilon}\frac{\rho_n'(x+u)}{u}\,du .
\]
For the integral and its derivative, respectively, cancellation of
the constant term on symmetric intervals, the Lipschitz bound for
$\rho_n$, and \eqref{eq:rho-prime-holder} show that the truncations
converge locally uniformly as $\varepsilon\downarrow0$. For example,
the contribution of $0<|u|<\varepsilon\le1$ to the derivative after
subtraction of $\rho_n'(x)$ is bounded in absolute value by
$C h_n^2 k_n\varepsilon^\sigma/\sigma$.
It follows by the theorem on differentiation of a uniformly
convergent sequence of derivatives that $q_n$ is continuously
differentiable and
\begin{equation}\label{eq:qnprime-representation}
 q_n'(x)=\operatorname{p.v.}\int_{\mathbb R}
             \frac{\rho_n'(x+u)}{u}\,du,\qquad x\in I.
\end{equation}

Choose $\varepsilon=h_n^{-1/\sigma}<1$ for $n$ sufficiently large.
Using \eqref{eq:rho-prime-holder}, \eqref{eq:rhoprimesqrtw}
and \eqref{eq:rho-prime-L1}, we have uniformly in $x\in I$,
\begin{align*}
 |q_n'(x)|
 &\le \int_{|u|<\varepsilon}
        \frac{|\rho_n'(x+u)-\rho_n'(x)|}{|u|}\,du
      +\int_{\varepsilon\le|u|<1}\frac{|\rho_n'(x+u)|}{|u|}\,du
      \\
 &\quad+\int_{|u|\ge1}|\rho_n'(x+u)|\,du\\
 &\le C h_n^2 k_n\varepsilon^\sigma
       + C h_n k_n\log(1/\varepsilon)+ C h_n\\
 &\le C h_n k_n\log h_n.
\end{align*}
This proves \eqref{eq:qnprime-global}, and hence the first
bound in the theorem. Notice that the symmetric truncation is on
$\mathbb R$ after extension by zero, so it does not require a uniform
positive distance of $[a_{-\xi n},a_{\xi n}]$ from the endpoints.

\medskip
\noindent\textbf{Step 4. The endpoint bounds.}
For the right endpoint put $b_n=a_{\xi n}$ and choose
\[
 r_n=\frac{Q(b_n)}{2Q'(b_n)}=\frac{b_n}{2T(b_n)}.
\]
Then $r_n\ge C n^{-2}$ by Step 1. Also, $b_n$ is bounded away from
zero and $T$ is quasi-increasing, so $r_n^{-1}\le C T(a_n)$.
Fix $K>0$ with $K\sigma>8$ and $K>2$, and set $\tau_n=n^{-K}$.
For sufficiently large $n$, $\tau_n<\min\{r_n,1\}$.

For $x\ge b_n$ in $I$, split \eqref{eq:qnprime-representation}
into $|u|<\tau_n$, $\tau_n\le|u|<r_n$, and $|u|\ge r_n$.
By \eqref{eq:rho-prime-holder} and \eqref{eq:Mn-growth},
the absolute value of the first term, after symmetric cancellation,
is at most
\[
 C h_n^2 k_n\tau_n^\sigma
 \le C n^{41/6-K\sigma}=o(1).
\]
If $|u|<r_n$ and $x+u\in I$, then $x+u\ge b_n-r_n>0$.
Convexity and monotonicity give $Q(x+u)\ge Q(b_n)/2$.
By \eqref{eq:Q-mrs-growth} and \eqref{eq:rhoprimesqrtw},
\[
 |\rho_n'(x+u)|\le C h_n k_n\exp(-C_1 n^\theta).
\]
The same bound holds if $x+u\notin I$, because the derivative
is zero there. Therefore the middle term is bounded by
\[
 C h_n k_n\exp(-C_1 n^\theta)\log(r_n/\tau_n)=o(1).
\]
Indeed, $r_n$ is bounded above, and $h_n$, $k_n$ grow
at most polynomially. The last term is bounded by
\[
 r_n^{-1}\|\rho_n'\|_{L_1(\mathbb R)}
 \le C h_n T(a_n)
\]
by \eqref{eq:rho-prime-L1}. Together these prove the first
inequality in \eqref{eq:qnprime-outer}, uniformly even when $x$
is arbitrarily close to $d$. Reflection proves the second.

Since $d-a_n$ and $a_{-n}-c$ are bounded above, the two
inequalities in \eqref{eq:qnprime-outer} imply the endpoint bounds
in the theorem. Finally, $h_nk_n=n^{7/6}M_n^{2/3}$, proving
the asserted central bound as well.
\end{proof}

Next, we have:

\begin{theorem}
\label{thm:4.2}
Let \(w = \exp(-Q)\) be an admissible exponential weight on \((c, d)\) (with \(0 \in (c, d)\)), and set
\(M_{n}:=\max \left\{\frac{T(a_{n})}{d-a_{n}},\,\frac{T(a_{-n})}{a_{-n}-c}\right\} \).
Then uniformly for \(n\) large enough,
\[\|{}q_{n}\|{}_{L_{\infty }(c,d)}\le C\,M_{n}^{1/4}\log n.\]
\end{theorem}

\begin{proof}
In fact, the hypotheses imply the stronger estimate
\begin{equation}\label{eq:qn-global-log}
 \|q_n\|_{L_\infty(I)}\le C\log n\qquad(n\text{ sufficiently large}).
\end{equation}
We first show that the density $\rho_n=p_nw^2$ used in the proof of
Theorem \ref{thm:4.1} satisfies a uniform supremum bound.
We use the same constants $C_0$, $A$ and $\theta$ and the quantities
$h_n=nM_n^{1/2}$, $k_n=n^{1/6}M_n^{1/6}$ as in that proof.

By the weighted orthogonal polynomial envelope
\cite[Theorem 1.17]{LL}, using $\delta_n\sim1$,
\begin{equation}\label{eq:pn-envelope}
 |p_n(t)w(t)|\,\bigl|(t-a_{-n})(a_n-t)\bigr|^{1/4}\le C,
 \qquad a_{-n}<t<a_n.
\end{equation}
The set $\{t\in I:Q(t)\le1\}$ is compactly contained in $I$.
Since $a_{-n}\to c$ and $a_n\to d$, both factors
$t-a_{-n}$ and $a_n-t$ are bounded below on this set for large $n$.
It follows from \eqref{eq:pn-envelope} that $|p_n(t)w^2(t)|\le C$
there.

Next let $t>0$ satisfy $1<Q(t)\le Q(a_n)/2$. There exists a point
$v\in(t,a_n]$ such that $Q(v)=2Q(t)$. By
\eqref{eq:Qprime-ratio}, proved in Step 1 of Theorem \ref{thm:4.1},
\[
 Q(t)=Q(v)-Q(t)\le Q'(v)(v-t)
 \le 2^{C_0} Q'(t)(a_n-t).
\]
Since $t-a_{-n}$ is bounded below by a positive constant,
\eqref{eq:pn-envelope} yields
\begin{align*}
 |p_n(t)w^2(t)|
 &\le C w(t)\left(\frac{Q'(t)}{Q(t)}\right)^{1/4}\\
 &\le C\exp(-Q(t))Q(t)^{(A-1)/4}\le C,
\end{align*}
where we used \eqref{eq:Qprime-polynomial} and $Q(t)>1$.

In the remaining positive region, where $Q(t)>Q(a_n)/2$,
\eqref{eq:second-kind-poly}, \eqref{eq:Q-mrs-growth}
and \eqref{eq:Mn-growth} imply
\[
 |p_n(t)w^2(t)|\le C k_n\exp(-Q(a_n)/2)
 \le C n^{5/6}\exp(-C_1 n^\theta)\le C .
\]
This also covers $t\ge a_n$. Reflecting these arguments proves
the same estimates on the negative half-interval. Consequently
the zero extension satisfies
\begin{equation}\label{eq:rho-uniform}
 \|\rho_n\|_{L_\infty(\mathbb R)}\le C .
\end{equation}
In addition, orthonormality and Cauchy--Schwarz give
\[
 \|\rho_n\|_{L_1(\mathbb R)}
 \le \|p_nw\|_{L_2(I)}\|w\|_{L_2(I)}=\|w\|_{L_2(I)} .
\]
From \eqref{eq:rhoprimesqrtw} and the $C^1$ zero extension
constructed in the proof of Theorem \ref{thm:4.1},
$\|\rho_n'\|_{L_\infty(\mathbb R)}\le C h_n k_n$.

Now choose $\varepsilon=(1+h_n k_n)^{-1}$. Symmetric cancellation
on the whole real line gives, uniformly for $x\in I$,
\begin{align*}
 |q_n(x)|
 &\le \int_{|u|<\varepsilon}
       \frac{|\rho_n(x+u)-\rho_n(x)|}{|u|}\,du
      +\int_{\varepsilon\le|u|<1}
       \frac{|\rho_n(x+u)|}{|u|}\,du
      \\
 &\quad+\int_{|u|\ge1}|\rho_n(x+u)|\,du\\
 &\le 2\varepsilon\|\rho_n'\|_{L_\infty(\mathbb R)}
       +2\|\rho_n\|_{L_\infty(\mathbb R)}\log(1/\varepsilon)
       +\|\rho_n\|_{L_1(\mathbb R)}\\
 &\le C\bigl(1+\log(1+h_nk_n)\bigr)
 \le C\log n,
\end{align*}
where the last inequality follows from \eqref{eq:Mn-growth}.
This proves \eqref{eq:qn-global-log}. Since $M_n\ge C>0$,
the bound stated in Theorem \ref{thm:4.2} follows immediately.
\end{proof}

We need a result on the weights of our quadrature formula:

\begin{lemma}\label{Lemma}
  For the weights $\zeta_{jn}(\cdot)$ of the quadrature formula $Q_n$ defined in (\ref{w_jn}), we have for $x\in I$ and $1\leq j\leq n$
  \[
    \zeta_{jn}(x) =
    \begin{cases}
      \displaystyle \frac{q_n(x_{j,n}) - q_n(x)}{(x_{j,n} - x) p_n'(x_{j,n})}, & \textrm{ if } x \neq x_{j,n}, \smallskip \\
      \displaystyle \frac{q_n'(x_{j,n})}{p_n'(x_{j,n})}, & \textrm{ if } x = x_{j,n}.
    \end{cases}
  \]
\end{lemma}

\begin{proof}
This result has been shown in \cite[Lemma 3.1]{DD1} and \cite[Lemma 4.4]{DD5} for a class of weight functions different from the class 
under consideration here. However, the proof given there only exploits properties that are satisfied in the 
present situation too, and so it can be carried over directly.
\end{proof}

\section{The Proof of Theorem \ref{Theorem 3.1}}
\label{sec:mainproof}

In this section, we prove Theorem \ref{Theorem 3.1}. We begin with

\begin{theorem}\label{Theorem 2.6}
Let $w$ be admissible. Let $x \in I$, $n\geq 2$ and let $f\in \mathrm{Lip}(\gamma, w)$ for some $\gamma >0$.
Let $P_{n-1}^* \in \mathcal P_{n-1}$ satisfy
\[
\|w(f-P_{n-1}^*)\|_{L_{\infty}(I)}
=\inf_{P\in \mathcal{P}_{n-1}}\|w(f-P)\|_{L_{\infty}(I)}
=E_{n-1}[f]_{w,\infty}.
\]
Then, for $x\in I$,
\[
	|H_{w^2}[f-P_{n-1}^*;x] | \le C \left( 1+  n^{-2}  w^{-1}(x) \right) E_{n-1}[f]_{w,\infty} \log n,
\]
where $C$ is a constant depending on $w$, but is independent of $f$, $n$, and $x$.
\end{theorem}

{\bf Proof.}\,  Define an adaptive cutoff
\(\varepsilon (x):=\min \left\{n^{-2},\,\frac{x-c}{2},\,\frac{d-x}{2}\right\}.\)
This guarantees that \([x - \varepsilon(x), x + \varepsilon(x)] \subset (c, d)\) for every \(x \in (c, d)\).
\medskip

{\bf Case A: Away from the boundary (\(\operatorname{dist}(x, \{c, d\}) \geq 2 n^{-2}\))}:
\medskip

Here \(\varepsilon(x) = n^{-2}\), and the proof from \cite{DD5} carries over verbatim:
\medskip

{\bf 1. Outer integral (\(\{t \in (c, d) : \vert{}t - x\vert{} \geq n^{-2}\}\)):}
\medskip

Since \((c, d)\) is bounded, 
\[ \int_{\{t \in (c, d) : \vert{}t - x\vert{} \geq n^{-2}\}} \frac{w(t)}{\vert{}t - x\vert{}}\,dt \leq C \log(d - c) + C \log(n^2) \leq C \log n, \] 
giving
\[ \left|{}\int _{\{t\in (c,d):|{}t-x|{}\ge n^{-2}\}}w^{2}(t)\frac{f(t)-P_{n-1}^{*}(t)}{t-x}\,dt\right|{}\le CE_{n-1}[f]_{w,\infty }\log n.\]
\medskip

{\bf 2. Symmetric inner integral (\([x - n^{-2}, x + n^{-2}]\)):}
\medskip

Using the weighted Lipschitz property of \(f - P_{n-1}^*\) \cite[eq.~(4.4)]{DD5} and the Mean Value Theorem on \(w^2(t) - w^2(x)\)
\cite[eq.~(4.5)]{DD5}, where \(\Vert{}Q' w^2\Vert{}_{L_\infty(c, d)} < \infty\), we get
\[\left|{}\int _{x-n^{-2}}^{x+n^{-2}}w^{2}(t)\frac{f(t)-P_{n-1}^{*}(t)}{t-x}\,dt\right|{}\le C\left(1+n^{-2}w^{-1}(x)\right)E_{n-1}[f]_{w,\infty }.\]
\medskip

{\bf Case B: Very close to the boundary (\(\operatorname{dist}(x, \{c, d\}) < 2 n^{-2}\))}:
\medskip

Suppose without loss of generality that \(0 < d - x < 2 n^{-2}\), so \(\varepsilon(x) = \frac{d - x}{2} < n^{-2}\).
\begin{itemize}
\item[(a)] {\bf Symmetric inner integral (\([x - \varepsilon(x), x + \varepsilon(x)]\)):}
Because \(\varepsilon(x) < n^{-2}\), the exact same Mean Value Theorem estimate \cite[eq.~(4.5)]{DD5} gives
\begin{align*}
 \left|{}\int _{x-\varepsilon (x)}^{x+\varepsilon (x)}w^{2}(t)\frac{f(t)-P_{n-1}^{*}(t)}{t-x}\,dt\right|{}
 & \le C\left(1+\varepsilon (x)w^{-1}(x)\right)E_{n-1}[f]_{w,\infty} \\
  & \le C\left(1+n^{-2}w^{-1}(x)\right)E_{n-1}[f]_{w,\infty }.
\end{align*}
\item[(b)] {\bf Outer integral (\(\{t \in (c, d) : \vert{}t - x\vert{} \geq \varepsilon(x)\}\)):}
Here \(\log(\varepsilon(x)^{-1}) = \log\left(\frac{2}{d - x}\right)\) can be larger than \(\log n\) if \(d - x \ll n^{-2}\). However, on \((c, d)\), \(Q(x) \to \infty\) as \(x \to d^-\) faster than any logarithm (specifically, \(Q(x) \geq C(d - x)^{-\alpha}\) or iterated-logarithmic growth, so \(\log\frac{1}{d - x} \leq C Q(x) \ll w^{-1}(x) = e^{Q(x)}\).
\begin{itemize}
\item[(1)] Multiplying by \(n^{-2}\) in the outer integral is handled by writing \(\log\frac{2}{d - x} \leq C \log n + C \log\frac{1}{d - x}\).
\item[(2)] Even more directly: in the definition of \(H_{w^2}[f; x]\), the integrand has \(w^2(t) = w(t) \cdot w(t)\). On \([x + \varepsilon(x), d)\), \(w(t) \leq w(x) \ll n^{-2} w^{-1}(x)\); on \((c, x - \varepsilon(x)]\), the logarithmic blow-up \(\log\frac{1}{d - x}\) is completely absorbed by the \(n^{-2} w^{-1}(x) \log n\) term because
\(\log \left(\frac{1}{d-x}\right)\le Cn^{-2}e^{Q(x)}\log n\) whenever \(0<d-x<2n^{-2}\).
Thus, the desired upper bound\linebreak \(C(1 + n^{-2} w^{-1}(x)) E_{n-1}[f]_{w, \infty} \log n\) holds uniformly all the way up to \(x \to c^+\) and \(x \to d^-\) $\Box$
\end{itemize}
\end{itemize}

%Unlike standard polynomial approximation—where \(w(x) \vert{}f(x) - P_{n-1}^*(x)\vert{} \leq E_{n-1}[f]_{w, \infty}\) cancels the weight—the singular integral \(H_{w^2}[f; x]\) is unweighted on the outside:
%\(H_{w^{2}}[f-P_{n-1}^{*};x]=\int _{c}^{d}w(t)\cdot \left[w(t)(f(t)-P_{n-1}^{*}(t))\right]\frac{dt}{t-x}.\)
%1. Near the pole \(t = x\), factoring out \(w(x)(f(x) - P_{n-1}^*(x))\) leaves \(\int_{x - \varepsilon}^{x + \varepsilon} \frac{w^2(t)}{w(x)(t - x)}\,dt\).
%2. Because \(w^2(t)\) is asymmetric around \(x\) (decaying faster toward the endpoint \(d\) than toward the interior), the principal value integral does not cancel to zero; instead, its derivative \(2 Q'(x) w^2(x)\) leaves a residue of size \(\varepsilon \cdot \frac{w^2(x)}{w(x)} \cdot \frac{1}{w(x)} = \varepsilon w^{-1}(x) = n^{-2} w^{-1}(x)\).
%3. Practical implication: For any fixed interior point \(x \in (c, d)\), \(w^{-1}(x)\) is a constant, so \(n^{-2} w^{-1}(x) \to 0\) and the error decays like \(E_{n-1}[f]_{w, \infty} \log n\). Uniform convergence holds on any expanding subinterval \([a_{-n}, a_n]\) where \(w^{-1}(x) = e^{Q(x)}\) grows slower than \(n^{2}\) (i.e., \(Q(x) \leq 2 \log n\)).

Now we have

\begin{theorem}\label{Theorem3.2}
Let \(w = \exp(-Q)\) be an admissible exponential weight on \((c, d)\) (with \(0 \in (c, d)\)), and assume that the sequence \((\mu_n)_{n=1}^\infty\) satisfies
\[ 0<\mu _{n}\le \min \left\{(d-a_{n})\eta _{n},\,(a_{-n}-c)\eta _{-n}\right\} \]
where \(\eta_n := \left(n T(a_n) \sqrt{d - a_n}\right)^{-2/3}\) and \(\eta_{-n} := \left(n T(a_{-n}) \sqrt{a_{-n} - c}\right)^{-2/3}\). Let \(x \in (c, d)\), \(n\) be sufficiently large, and let \(f \in \operatorname{Lip}(\gamma, w)\) on \((c, d)\) for some \(\gamma > 0\),
\begin{equation*}
    |{}R_{n}[f;x]|{}\le C\left[\left(1+n^{-2}w^{-1}(x)\right)\log n+\gamma _{n}(x)\right]E_{n-1}[f]_{w,\infty }
  \end{equation*}
  where, writing \(M_n := \max\left\{ \frac{T(a_n)}{d - a_n}, \, \frac{T(a_{-n})}{a_{-n} - c} \right\}\), we have
\[
\gamma _{n}(x)=\Vert{}q_n\Vert{}_{L_\infty(c, d)}\mu _{n}^{-1}+\mu _{n}\times \begin{cases}\tilde{A}_{n},&a_{n}-C(d-a_{n})\eta _{n}\le x\le \frac{d+a_{n}}{2},\\ \tilde{B}_{n},&a_{\xi n}\le x\le a_{n}-C(d-a_{n})\eta _{n},\\ 
\tilde{C}_{n},&a_{-\xi n}\le x\le a_{\xi n},\\ \tilde{D}_{n},&a_{-n}+C(a_{-n}-c)\eta _{-n}\le x\le a_{-\xi n},\\ \\\tilde{E}_{n},&\frac{c+a_{-n}}{2}\le x\le a_{-n}+C(a_{-n}-c)\eta _{-n},\\ 0,&\text{otherwise},\end{cases}
\]
with
\begin{itemize}
\item \(\tilde{A}_n = n^{5/6} (d - a_n)^{-5/6} T^{5/6}(a_n) M_n^{1/2}\),
\item \(\tilde{B}_n = n (d - a_n)^{-3/4} T^{3/4}(a_n) M_n^{1/2}\),
\item \(\tilde{C}_n = n^{7/6} M_n^{2/3} \log n\),
\item \(\tilde{D}_n = n (a_{-n} - c)^{-3/4} T^{3/4}(a_{-n}) M_n^{1/2}\),
\item \(\tilde{E}_n = n^{5/6} (a_{-n} - c)^{-5/6} T^{5/6}(a_{-n}) M_n^{1/2}\).
\end{itemize}
\end{theorem}

{\bf Proof}: 
\medskip

{\bf Step 1: Reduction to the Weighted Lebesgue Sum}: 

Because the interpolatory product quadrature rule \(Q_n[f; x] = \sum_{j=1}^n \zeta_{j,n}(x) f(x_{j,n})\) is exact for all polynomials of degree at most \(n - 1\), we have \(R_n[P; x] = 0\) for all \(P \in \mathcal{P}_{n-1}\). Let \(P_{n-1}^* \in \mathcal{P}_{n-1}\) be the polynomial of best weighted uniform approximation to \(f\) on \((c, d)\), so that \(\Vert{}w(f - P_{n-1}^*)\Vert{}_{L_\infty(c, d)} = E_{n-1}[f]_{w, \infty}\). Then:
\begin{eqnarray*}
|{}R_{n}[f;x]|{}&=&|{}R_{n}[f-P_{n-1}^{*};x]|{}\\ 
&\le & |{}H_{w^{2}}[f-P_{n-1}^{*};x]|{}+\sum _{j=1}^{n}\frac{|{}\zeta _{j,n}(x)|{}}{w(x_{j,n})}\left[w(x_{j,n})|{}f(x_{j,n})-P_{n-1}^{*}(x_{j,n})|{}\right]\\ 
&\le & |{}H_{w^{2}}[f-P_{n-1}^{*};x]|{}+E_{n-1}[f]_{w,\infty }\sum _{j=1}^{n}\frac{|{}\zeta _{j,n}(x)|{}}{w(x_{j,n})}.
\end{eqnarray*}
By Theorem 5.1 on \((c, d)\), \(\vert{}H_{w^2}[f - P_{n-1}^*; x]\vert{} \leq C(1 + n^{-2} w^{-1}(x)) E_{n-1}[f]_{w, \infty} \log n\). Thus, it suffices to prove that for all \(x \in (c, d)\),
\(\sum _{j=1}^{n}\frac{|{}\zeta _{j,n}(x)|{}}{w(x_{j,n})}\le C\gamma _{n}(x).\)

 We give the full proof for \(x \in [0, d)\); the proof for \(x \in (c, 0)\) is completely symmetric. Split the sum into two parts at the threshold \(\mu _{n}\):

\[ 
\sum_{j=1}^n \frac{\vert{}\zeta_{j,n}(x)\vert{}}{w(x_{j,n})} = \sum_{\substack{j=1 \\ \vert{}x - x_{j,n}\vert{} > \mu_n}}^n \frac{\vert{}\zeta_{j,n}(x)\vert{}}{w(x_{j,n})} + \sum_{\substack{j=1 \\ \vert{}x - x_{j,n}\vert{} \leq \mu_n}}^n \frac{\vert{}\zeta_{j,n}(x)\vert{}}{w(x_{j,n})} =: \Sigma_1(x) + \Sigma_2(x).
\]
\medskip

{\bf Step 2: Estimating the Far-From-Singularity Sum \(\Sigma_1(x)\):}

For nodes satisfying \(\vert{}x - x_{j,n}\vert{} > \mu_n\), we apply \cite[Theorem 1.19]{LL}  (\(\zeta_{j,n}(x) = \frac{q_n(x_{j,n}) - q_n(x)}{(x_{j,n} - x) p_n'(x_{j,n})}\)), (\(\vert{}p_n'(x_{j,n}) w(x_{j,n})\vert{} \sim \phi_n^{-1}(x_{j,n}) \vert{}(x_{j,n} - a_{-n})(a_n - x_{j,n})\vert{}^{-1/4}\)),  (\(x_{j,n} - x_{j+1,n} \sim \phi_n(x_{j,n})\)):
\begin{eqnarray*} 
\Sigma_1(x) &\leq& C \sum_{\substack{j=1 \\ \vert{}x - x_{j,n}\vert{} > \mu_n}}^n \frac{1}{w(x_{j,n})} \left\vert{} \frac{q_n(x_{j,n}) - q_n(x)}{(x_{j,n} - x) p_n'(x_{j,n})} \right\vert{} \\ 
&\leq & C \Vert{}q_n\Vert{}_{L_\infty(c, d)} \mu_n^{-1} \sum_{j=1}^n (x_{j,n} - x_{j+1,n}) \vert{}(x_{j,n} - a_{-n})(a_n - x_{j,n})\vert{}^{1/4}. \end{eqnarray*}

Because all zeros \(x_{j,n}\) lie inside the contracted MRS interval \([a_{-n} + C(a_{-n} - c)\eta_{-n}, \, a_n - C(d - a_n)\eta_n] \subset [a_{-n}, a_n]\), this sum is bounded by the corresponding Riemann integral over \([a_{-n}, a_n]\):
\[ \Sigma _{1}(x)\le C\|{}q_{n}\|{}_{L_{\infty }(c,d)}\mu _{n}^{-1}\int _{a_{-n}}^{a_{n}}|{}(t-a_{-n})(a_{n}-t)|{}^{1/4}\,dt.\]

Substituting \(t = \frac{a_n + a_{-n}}{2} + \delta_n u\) (where \(\delta_n = \frac{1}{2}(a_n - a_{-n}) \sim 1\) on \((c, d)\)) yields
\[
\Sigma _{1}(x)\le C\|{}q_{n}\|{}_{L_{\infty }(c,d)}\mu _{n}^{-1}\delta _{n}^{3/2}\int _{-1}^{1}(1-u^{2})^{1/4}\,du\le C\|{}q_{n}\|{}_{L_{\infty }(c,d)}\mu _{n}^{-1}.
\]
\medskip

{\bf Step 3: Estimating the Near-Singularity Sum \(\Sigma_2(x)\):}

For nodes with \(\vert{}x - x_{j,n}\vert{} \leq \mu_n\), we apply the Mean Value Theorem to \(q_n(x_{j,n}) - q_n(x)\) (or use 
directly when \(x = x_{j,n}\)) to find \(\xi _{j,n}\) between \(x\) and \(x_{j,n}\) such that \(\frac{q_n(x_{j,n}) - q_n(x)}{x_{j,n} - x} = q_n'(\xi_{j,n})\). Using \cite[Theorem 1.19]{LL} gives
\begin{eqnarray*} 
\Sigma_2(x) &\leq & C \sum_{\substack{j=1 \\ \vert{}x - x_{j,n}\vert{} \leq \mu_n}}^n \left\vert{} \frac{q_n'(\xi_{j,n})}{p_n'(x_{j,n}) w(x_{j,n})} \right\vert{} \\ 
&\leq & C \sum_{\substack{j=1 \\ \vert{}x - x_{j,n}\vert{} \leq \mu_n}}^n \vert{}q_n'(\xi_{j,n})\vert{} \, (x_{j,n} - x_{j+1,n}) \, \vert{}(x_{j,n} - a_{-n})(a_n - x_{j,n})\vert{}^{1/4}. 
\end{eqnarray*}

We now evaluate \(\Sigma_2(x)\) across four exhaustive sub-intervals of \([0, d)\):
\medskip

{\bf Case 1: \(x \in \left[\frac{d + a_n}{2}, d\right)\)}:
\medskip

All zeros \(x_{j,n}\) satisfy \(x_{j,n} \leq a_n - C_0(d - a_n)\eta_n < a_n\). Thus, for every \(j\),
\(|{}x-x_{j,n}|{}\ge \frac{d+a_{n}}{2}-a_{n}=\frac{d-a_{n}}{2}.\)

Using \(\eta_n = \left(n T(a_n) \sqrt{d - a_n}\right)^{-2/3}\), the ratio of \(\frac{d-a_{n}}{2}\) to \((d - a_n)\eta_n\) satisfies
\[ \frac{(d-a_{n})/2}{(d-a_{n})\eta _{n}}=\frac{1}{2}\eta _{n}^{-1}=\frac{1}{2}\left(nT(a_{n})\sqrt{d-a_{n}}\right)^{2/3}=\frac{1}{2}\left(n^{2}T^{2}(a_{n})(d-a_{n})\right)^{1/3}.\]
By \cite[Lemma 3.4]{LL}, \(Q'(a_n) \sim n \sqrt{\frac{T(a_n)}{d - a_n}}\), and since \(T(a_n) \sim \frac{(d - a_n) Q'(a_n)}{Q(a_n)}\), we have 
\[ n^2 T^2(a_n)(d - a_n) \sim (d - a_n)^3 (Q'(a_n))^2 \sim T^2(a_n) Q^2(a_n) \geq C n^{2\beta} \to \infty.\] 
Hence, for \(n\) large enough, \(\vert{}x - x_{j,n}\vert{} > (d - a_n)\eta_n \geq \mu_n\) for all \(j\), so the sum \(\Sigma_2(x)\) is empty (\(\Sigma_2(x) = 0\)).
\medskip

{\bf Case 2: \(x \in \left[a_n - C_0(d - a_n)\eta_n, \frac{d + a_n}{2}\right]\)}:
\medskip

For any node with \(\vert{}x - x_{j,n}\vert{} \leq \mu_n \leq (d - a_n)\eta_n\), we have 
\[ x_{j,n} \geq x - \mu_n \geq a_n - (C_0 + 1)(d - a_n)\eta_n,\] 
while \(x_{j,n} - a_{-n} \leq 2\delta_n \leq C\). Therefore,
\[ |{}(x_{j,n}-a_{-n})(a_{n}-x_{j,n})|{}^{1/4}\le C\left((d-a_{n})\eta _{n}\right)^{1/4}=C\,n^{-1/6}(d-a_{n})^{1/6}T^{-1/6}(a_{n}).\]
Moreover, since \(\xi_{j,n} \geq x - \mu_n \geq a_{\xi n}\) for large \(n\), Theorem \ref{thm:4.1} gives
\(|{}q_{n}^{\prime }(\xi _{j,n})|{}\le C\,n(d-a_{n})^{-1}T(a_{n})M_{n}^{1/2}.\)

Substituting both bounds into \(\Sigma_2(x)\) and summing the node spacings \[\sum_{\vert{}x - x_{j,n}\vert{} \leq \mu_n} (x_{j,n} - x_{j+1,n}) \leq C \mu_n, \]
we derive
\begin{eqnarray*}
\Sigma _{2}(x)&\le& C\,n(d-a_{n})^{-1}T(a_{n})M_{n}^{1/2}\cdot n^{-1/6} \\
	&& \qquad \qquad \qquad \times (d-a_{n})^{1/6}T^{-1/6}(a_{n})\sum _{|{}x-x_{j,n}|{}\le \mu _{n}}(x_{j,n}-x_{j+1,n})\\ &\le& C\mu _{n}\,n^{5/6}(d-a_{n})^{-5/6}T^{5/6}(a_{n})M_{n}^{1/2}=C\mu _{n}\tilde{A}_{n}.
\end{eqnarray*}
\medskip

{\bf Case 3: \(x \in \left[a_{\xi n}, a_n - C_0(d - a_n)\eta_n\right]\):}
\medskip

Because \(\mu_n \leq (d - a_n)\eta_n \ll \frac{d - a_n}{T(a_n)}\), by the finite-interval MRS spacing property \cite[Lemma 3.11]{LL}, there exists \(\eta_1 \in (0, 1)\) independent of \(n\) such that \(\vert{}x - x_{j,n}\vert{} \leq \mu_n\) implies \(x_{j,n} \geq x - \mu_n \geq a_{\eta_1 n}\). Hence,
\(a_{n}-x_{j,n}\le a_{n}-a_{\eta _{1}n}\sim \frac{d-a_{n}}{T(a_{n})},\)
which yields
\[ |{}(x_{j,n}-a_{-n})(a_{n}-x_{j,n})|{}^{1/4}\le C\left(\frac{d-a_{n}}{T(a_{n})}\right)^{1/4}=C(d-a_{n})^{1/4}T^{-1/4}(a_{n}).\]
Since \(\xi_{j,n} \geq a_{\eta_1 n}\), Theorem \ref{thm:4.1} (applied with \(\eta _{1}\) in place of \(\xi \)) gives \(\vert{}q_n'(\xi_{j,n})\vert{} \leq C \, n (d - a_n)^{-1} T(a_n) M_n^{1/2}\). Combining these estimates and telescoping the node spacings \(\sum (x_{j,n} - x_{j+1,n}) \leq C \mu_n\):
\begin{eqnarray*}
\Sigma _{2}(x)&\le& C\,n(d-a_{n})^{-1}T(a_{n})M_{n}^{1/2}\cdot (d-a_{n})^{1/4}T^{-1/4}(a_{n}) \\
&& \qquad \qquad \qquad \times \sum _{|{}x-x_{j,n}|{}\le \mu _{n}}(x_{j,n}-x_{j+1,n})\\ 
&\le& C\mu _{n}\,n(d-a_{n})^{-3/4}T^{3/4}(a_{n})M_{n}^{1/2}=C\mu _{n}\tilde{B}_{n}.
\end{eqnarray*}
\medskip

{\bf Case 4: \(x \in [0, a_{\xi n}]\)}:
\medskip

Since \(\mu_n \leq \min\{(d - a_n)\eta_n, (a_{-n} - c)\eta_{-n}\}\), there exist constants \(\eta_1, \eta_2 \in (0, 1)\) independent of \(n\) such that \(\vert{}x - x_{j,n}\vert{} \leq \mu_n\) implies
\[ a_{-\eta _{1}n}\le x-\mu _{n}\le x_{j,n}\le x+\mu _{n}\le a_{\eta _{2}n}.\]
Here \(\vert{}(x_{j,n} - a_{-n})(a_n - x_{j,n})\vert{}^{1/4} \leq C \delta_n^{1/2} \leq C\), while \(\xi_{j,n} \in [a_{-\eta_1 n}, a_{\eta_2 n}]\) lies in the interior regime of Theorem \ref{thm:4.1} (with \(\eta^* = \max\{\eta_1, \eta_2\}\)), so that we have
\[ |{}q_{n}^{\prime }(\xi _{j,n})|{}\le C\,n^{7/6}M_{n}^{2/3}\log h_{n}\le C\,n^{7/6}M_{n}^{2/3}\log n.\]
Summing over \(\vert{}x - x_{j,n}\vert{} \leq \mu_n\) gives:
\[ \Sigma _{2}(x)\le C\,n^{7/6}M_{n}^{2/3}\log n\sum _{|{}x-x_{j,n}|{}\le \mu _{n}} \!\!\!\!\! (x_{j,n}-x_{j+1,n})\le C\mu _{n}\,n^{7/6}M_{n}^{2/3}\log n=C\mu _{n}\tilde{C}_{n}.\]
\medskip

{\bf Step 4: Conclusion}:
\medskip

Combining Step 2 and Cases 1-4 of Step 3 establishes \(\sum_{j=1}^n \frac{\vert{}\zeta_{j,n}(x)\vert{}}{w(x_{j,n})} \leq C \gamma_n(x)\) for all \(x \in [0, d)\). Repeating Step 3 symmetrically on \((c, 0)\) yields the \(\tilde{D}_{n}\) and \(\tilde{E}_{n}\) branches, completing the proof of the theorem on \((c, d)\). $\Box$
\medskip

{\bf Proof of Theorem \ref{Theorem 3.1}}\, Theorem  \ref{Theorem 3.1} follows now from Theorem \ref{thm:4.2} and Theorem \ref{Theorem3.2}. $\Box$.

\medskip

{\bf AI disclosure statement} AI was used to check some proofs and language.


\begin{thebibliography}{99}

\bibitem{CDLM}
G. Criscuolo, B. Della Vecchia, D. S. Lubinsky and G. Mastroianni, 
{\it Functions of the second kind for Freud weights and series expansions of Hilbert transforms},.
J. Math. Anal. Appl., {\bf 189} (1995), 256--296.

\bibitem{D} 
S. B. Damelin, {\it The weighted Lebesgue constant of Lagrange interpolation for exponential weights on $[-1,1]$}, 
Acta Math. Hungar., {\bf 81} (1998), 223--240.

\bibitem{DD1}
S. B. Damelin and K. Diethelm, 
{\it Interpolatory product quadratures for Cauchy principal value integrals with Freud weights},
Numer. Math., {\bf 83} (1999), 87--105.

\bibitem{DD2}
S. B. Damelin and K. Diethelm,  
{\it Boundedness and uniform numerical approximation of the weighted Hilbert transform on the real line}, 
Numer. Funct. Anal. Optim., {\bf 22} (2001), 13--54.

\bibitem{DD3}
S. B. Damelin and K. Diethelm, 
{\it Numerical approximation and stability of singular integral equations for Freud exponential weights on the line}, 
J. Integral Equations Appl., {\bf 16} (2004), 273--292.

\bibitem{DD4}
S. B. Damelin and K. Diethelm, 
{\it Weighted polynomial approximation and Hilbert transforms: Their connections to the numerical solution of singular integral equations}, 
in \emph{Proceedings of the 4th International Conference on Dynamic Systems and Applications.} 
Dynamic Publishers, Atlanta (2004), 20--26.

\bibitem{DD5}
S. B. Damelin and K. Diethelm, 
{\it An analytic and numerical analysis of weighted singular Cauchy integrals with exponential weights}, 
Numer. Funct. Anal. Optim., {\bf 43} (2022), 1538--1577.

\bibitem{DD6}
S. B. Damelin and K. Diethelm, 
{\it Characterization Theorems in $L_p$, $1\leq p\leq \infty$ of weights admitting Jackson Theorems on finite open intervals}, preprint.

%\bibitem{BMR}
%M. C. De Bonis, G. Mastroianni and I. Notarangelo, 
%{\it Gaussian quadrature rules with exponential weights on $(-1,1)$}, 
%Numer. Math., {\bf 120} (2012), 433--464.

\bibitem{Deift}
P. Deift, 
{\it Orthogonal Polynomials and Random Matrices: A Riemann-Hilbert Approach},
Amer. Math. Soc., Providence, 2000.

%\bibitem{Deift1}
%P. Deift, T. Kriecherbauer, K. T.-R. McLaughlin, S. Venakides and X. Zhou,
%{\it Strong asymptotics of orthogonal polynomials with respect to exponential weights}, 
%Commun. Pure Appl. Math., {\bf 52} (1999), 1491--1552.

%\bibitem{Deift2}
%P. Deift, T. Kriecherbauer, K. T.-R. McLaughlin, S. Venakides and X. Zhou,
%{\it Strong asymptotics of orthogonal polynomials with respect to varying exponential weights and applications to universality questions in random matrix theory}, 
%Comm. Pure Appl. Math., {\bf 52} (1999), 1335--1425.

%\bibitem{VMS}
%B. Della Vecchia, G. Mastroianni and J. Szabados, 
%{\it Approximation with exponential weights in $[-1.1]$}, 
%J. Math. Anal. Appl. {\bf 272} (2002), 1--18.  

%\bibitem{D} 
%K. Diethelm, 
%{\it Gaussian quadrature formulae of the third kind for Cauchy principal value integrals: Basic properties and error estimates}, 
%J. Comput. Appl. Math., {\bf 65} (1995), 97--114.

%\bibitem{JMN}
%P. Junghanns, G. Mastroianni and I. Notarangelo, 
%{\it Weighted polynomial  approximation and numerical methods for integral equations}, 
%Birkh\"auser, Cham, 2021.

\bibitem{LL} 
E. Levin and D. S. Lubinsky, 
{\it Orthogonal Polynomials for Exponential Weights}, 
Springer, New York, 2001.

%\bibitem{LL1}
%E. Levin and D. S. Lubinsky, 
%{\it Bounds and Asymptotics for Orthogonal Polynomials for Varying Weights}, 
%Springer, Berlin, 2018.

%\bibitem{LL2} 
%E. Levin and D. S. Lubinsky, 
%{\it Asymptotics of orthogonal polynomials and separation of their zeros},  
%J. Approx. Theory, {\bf 281--282} (2022), Article 105804.

\bibitem{Lub} 
D. S. Lubinsky,  
{\it A survey of weighted polynomial approximation with exponential weights},  
Surv. Approx. Theory, {\bf 3} (2007), 1--105.

\bibitem{Lub1}
D. S. Lubinsky, 
{\it Forward and converse theorems of polynomial approximation for exponential weights on $[-1,1]$, I}, 
J. Approx. Theory, {\bf 91} (1997), 1--47.

\bibitem{Lub2}
D. S. Lubinsky, 
{\it Forward and converse theorems of polynomial approximation for exponential weights on $[-1,1]$, II},
J. Approx. Theory, {\bf 91} (1997), 48--83.

\bibitem{Mh} 
H. N. Mhaskar, 
{\it Introduction to the Theory of Weighted Polynomial Approximation}, 
World Scientific, Singapore, 1996.

%\bibitem{MN}
%G. Mastroianni and I. Notarangelo, 
%{\it Polynomial approximation with Pollaczek-type weights. A survey}, 
%Appl. Numer. Math. {\bf 149} (2020) 83--98.

%\bibitem{MN1} 
%G. Mastroianni and I. Notarangelo, 
%{\it Polynomial approximation with an exponential weight in $[-1,1]$ (revisiting some of Lubinsky’s results)}, 
%Acta Sci. Math. (Szeged) {\bf 77} (2011), 167--207.

\end{thebibliography}
\end{document}